\documentclass[11pt]{amsart}

\usepackage[T1]{fontenc}
\usepackage[utf8]{inputenc}
\usepackage{lmodern}
\usepackage{microtype}
\usepackage{amsmath,amssymb,mathtools}
\usepackage{amsthm}
\usepackage{booktabs}
\usepackage{tikz}
\usepackage[margin=1in]{geometry}
\usepackage[colorlinks=true,linkcolor=blue,citecolor=blue,urlcolor=blue]{hyperref}

\newtheorem{theorem}{Theorem}
\newtheorem{corollary}[theorem]{Corollary}
\newtheorem{lemma}[theorem]{Lemma}
\newtheorem{proposition}[theorem]{Proposition}
\numberwithin{equation}{section}
\allowdisplaybreaks[1]

\newcommand{\doi}[1]{\href{https://doi.org/#1}{\nolinkurl{doi:#1}}}
\newcommand{\arx}[1]{\href{https://arxiv.org/abs/#1}{\nolinkurl{arXiv:#1}}}

\newcommand{\Q}{\mathbb Q}
\newcommand{\Z}{\mathbb Z}

\newcommand{\SD}{\operatorname{SD}}
\newcommand{\rv}{\mathbf r}

\title[Sum--difference exponents and rational complexity]
{A proof of Tao's conjecture on sum--difference exponents and rational complexity}
\author{Eric Li}
\date{23 December 2026}
\thanks{Email address: \href{mailto:eric.li@princeton.edu}{eric.li@princeton.edu}.}
\thanks{All numbered results of this paper have been formally verified in Lean; see Section~\ref{sec:formalisation} and~\cite{LeanSlopes}.}

\hypersetup{
  pdftitle={A proof of Tao's conjecture on sum-difference exponents and rational complexity},
  pdfauthor={Eric Li},
  pdfkeywords={arithmetic projections, sums of dilates, interpolation, Shannon entropy, formal verification}
}

\makeatletter
\def\@setauthors{%
  \begingroup
  \def\thanks{\protect\thanks@warning}%
  \trivlist
  \centering\footnotesize \@topsep30\p@\relax
  \advance\@topsep by -\baselineskip
  \item\relax
  \author@andify\authors
  \def\\{\protect\linebreak}%
  \MakeUppercase{\authors}\par
  \vspace{0.75em}%
  {\normalfont\normalsize Princeton University\par}%
  \endtrivlist
  \endgroup
}
\makeatother

\begin{document}

\begin{abstract}
We prove the conjecture following (1.7) in Tao's paper on
sum--difference exponents for boundedly many slopes. Suppose the projections $x+ry$ of a finite
set of rational pairs have at most $N$ values each for $r$ in a set
$R$ consisting of $0,1,\infty$ and $k$ additional rational slopes,
where the projection at infinity is $y$. For $s\in\Q\setminus R$,
let $\SD(R;s)$ be the least exponent $\sigma$ for which $x+sy$
always takes at most $N^\sigma$ values. We prove
$2-\SD(R;s)\asymp_k 1/D$, where $D$ measures the degree and
coefficient size needed to express $s$ as a quotient of integer
polynomials in the additional slopes.

The main step is an interpolation inequality. We encode many
independent elements of a difference set in the coefficients of one
polynomial, so that the cost of sampling the polynomial is shared
among them. For the reverse estimate, comparing sets of polynomial
values at two nearby degrees removes a logarithmic loss. Examples
show why the lower bound must depend on $k$. The results of this paper have been
formally verified in Lean.
\end{abstract}

\maketitle

\section{The projection problem}\label{sec:intro}

Let $E$ be a finite nonempty subset of $\Q^2$. Suppose its two
coordinate projections and the set of sums $x+y$ all have size at
most $N$. How large can the set of values of $x+sy$ be?
The two coordinates alone give the bound $N^2$. To see why it can be
difficult to save a power of $N$, take a positive integer $D$ and set
\[
 E=\{0,\ldots,2^D-1\}^2,\qquad s=2^D .
\]
The output $x+sy$ determines both coordinates, whereas each of the
three inputs has at most $2^{D+1}$ values. Thus any exponent
valid for all $E$ must be at least $2D/(D+1)$ for this multiplier.

The example uses the fact that multiplication by $2^D$ shifts the
binary digits of $y$ past all the digits of $x$. What changes if
we are also given a bound on $x+ry$? A large multiplier $s$ can be
a very short expression in $r$. For instance, if $r=s-1$, the
relation $s=1+r$ uses only one addition, however large $s$ is.
Tao \cite{Tao} proposed measuring the difficulty of the projection
problem by the complexity of such expressions.

\subsection{Definitions and main result}
For $r\in\Q$ let $\pi_r(x,y)=x+ry$ and let $\pi_\infty(x,y)=y$. Fix
\[
 R=\{0,1,\infty,r_1,\ldots,r_k\},\qquad
 \rv=(r_1,\ldots,r_k)\in\Q^k,\qquad s\in\Q\setminus R,
\]
where $|R|=k+3$. Write $\SD(R;s)$ for the least nonnegative $\sigma$
such that
\begin{equation}\label{eq:proj}
 |\pi_s(E)|\le\Big(\max_{r\in R}|\pi_r(E)|\Big)^\sigma
 \qquad\text{for all finite nonempty } E\subset\Q^2 .
\end{equation}
The exponent two works, and the inequalities defining the admissible
exponents are closed. Section~\ref{sec:entropy} gives the equivalent
entropy formulation of \cite[(1.1)]{Tao}.

The \emph{rational complexity} $D=D(R;s)$ is the least positive integer
such that
\begin{equation}\label{eq:ratio}
 s=\frac{P(\rv)}{Q(\rv)},\qquad Q(\rv)\ne0,
\end{equation}
where $P,Q$ have total degree at most $D$ and integer coefficients
of magnitude at most $2^D$. Thus each polynomial is a sum of
$c_\alpha z_1^{\alpha_1}\cdots z_k^{\alpha_k}$ with
$\alpha_1+\dots+\alpha_k\le D$ and $|c_\alpha|\le2^D$. Constant
polynomials suffice for existence. We follow \cite[Definition~1.1]{Tao}
with the convention $D\ge1$. If one allows $D=0$, the only possible output
outside $R$ at that value is $-1$.

\emph{One output, two complexities.}
Fix an integer $m\ge2$ and set $s=2^{2m}$. With one extra slope $r_1=s-1$ the
complexity is one, as above. With $r_1=2$ it is exactly $m$.
Indeed $P(z)=2^m z^m$ and $Q=1$ work. For any smaller candidate
$d$, the integer $Q(2)$ has magnitude at least one when nonzero,
whereas
\[
 |P(2)|\le 2^d(1+2+\cdots+2^d)
          =2^d(2^{d+1}-1)<2^{2m}.
\]
The output and the number of inputs have stayed fixed. Only the
extra input has changed.

\begin{theorem}\label{thm:main}
For every $k\ge0$ and all such $R,s$ one has
\begin{equation}\label{eq:main}
 \frac{c_k}{D}\le 2-\SD(R;s)\le\frac{6(3k+1)\log 2}{D},
 \qquad
 c_k=\frac{1}{360000(k+1)^2(\lfloor\log_2(4k+2)\rfloor+3)} .
\end{equation}
In particular $2-\SD(R;s)\asymp_k 1/D$.
\end{theorem}

Tao proved this order for $k=0$. For general fixed $k$, his
Theorem~1.3 gives
\[
 D^{-(k+1)}\ll_k 2-\SD(R;s)\ll_k D^{-1}\log(2+D).
\]
Theorem~\ref{thm:main} proves the first of the two tentative conjectures
on page~5 of \cite{Tao}, the one following (1.7). For four input
slopes, for instance, the lower estimate for $2-\SD(R;s)$ improves
from order $D^{-2}$ to order $D^{-1}$, and the upper estimate loses
its logarithm. Section~\ref{sec:examples} shows why the lower bound
must depend on $k$.

The second conjecture, following (1.8) in \cite{Tao}, concerns the
leading constant for three inputs. As reduced fractions $a/b$ tend
to a real number $\alpha$ with $b\to\infty$, Tao asks whether
\[
 \big(2-\SD(\{0,1,\infty\};a/b)\big)\log b\longrightarrow c_\alpha,
\]
where $c_\alpha$ is defined by the variational problem in his (1.9).
We know of no proof.

\emph{The three-input case.}
For coprime integers $a,b$ with $b>0$ and $a/b\notin\{0,1\}$,
Shin's Gaussian construction \cite{Shin} gives
\[
 2-\SD(\{0,1,\infty\};a/b)
 \le \frac{\log(4/3)}{\log(a^2-ab+b^2)+\log(4/3)} .
\]
This is sharper than the explicit upper bound in \eqref{eq:main}
for $k=0$. The point of Theorem~\ref{thm:main} is that the order
$1/D$ persists when any fixed number of further slopes is prescribed.

At $s=-1$, Shin's estimate \cite{Shin} and Zong's construction
with integer triples \cite[Theorem~1]{Zong} give the same improved
lower bound for the classical difference projection
\[
 \SD(\{0,1,\infty\};-1)\ge \log_2(2\sqrt{3})
 =\frac{\log 12}{\log 4}=1.79248\ldots .
\]
Zong projects finitely many integer vectors to the real line.
The coefficients of this projection may be taken rational, since
only finitely many hyperplanes have to be avoided.
For upper bounds see Tomar \cite{Tomar} and Farnamfar
\cite{Farnamfar}. Tao's table \cite{Table} records further estimates.

Bourgain \cite{Bourgain} introduced a sum--difference estimate into
the study of Kakeya sets. Katz and Tao \cite{KT,KT2} developed the
method of arithmetic projections. The arithmetic Kakeya problem asks
how close an exponent can come to one as the input set varies
\cite{GR}. Here the number of inputs is fixed and the relevant
endpoint is two.

\subsection{Two uses of polynomial evaluation}

Call $2-\SD(R;s)$ the \emph{deficit}. A small deficit means that
some set of pairs comes close, on a logarithmic scale, to having
$N^2$ output values. It is useful to keep the directions of the two
bounds in mind.

\emph{To make the deficit small, construct one set.}
Section~\ref{sec:boxes} uses values of low-degree polynomials as
coordinates. A collision at the output would express $s$ at lower
complexity, so all output values are distinct. The remaining task
is to keep the input projections small.

For $D\ge2$ we compare the scales $j$ and $2j$. A bound on the
growth between them gives an average over a positive fraction of
the available degrees. At some degree in this range, passing to the
next degree increases the logarithm of the set size by a factor
of at most $1+O_k(1/D)$.

\emph{To bound the deficit from below, control every set.}
Imagine first that the pairs form a square $A\times(-A)$, where
$A$ is a finite set of rationals. A finite slope $r$ gives the
difference set $A-rA$, and the projection at infinity is $-A$.
The relevant implication is
\[
 \left.
 \begin{array}{c}
 |A-A|\le K|A|\\
 |A-r_i A|\le K|A|\quad(1\le i\le k)
 \end{array}
 \right\}
 \quad\Longrightarrow\quad |A-sA|\le K^C|A|.
\]
Our goal is $C=O_k(D)$. Proposition~\ref{prop:transfer} shows
that this suffices even for arbitrary sets of pairs. More precisely,
the implication costs a factor $14$ and an additive $8$ in the
denominator of the resulting deficit bound $1/(14C+8)$.

The obstacle is that a polynomial of degree $D$ can have many more
than $D$ terms. Bounding its terms individually is too expensive.
Section~\ref{sec:sample} develops an interpolation argument that
controls many independent differences at once.
Section~\ref{sec:cost} applies it to the numerator and denominator
in \eqref{eq:ratio}. Section~\ref{sec:transfer} then returns to
arbitrary pairs. The examples in Section~\ref{sec:examples} and
the entropy formulation in Section~\ref{sec:entropy} can be read
separately.

\subsection{Formalisation}\label{sec:formalisation}

Every numbered result of this paper has been formalised in Lean~4 using
mathlib (both \texttt{v4.33.1}): both theorems, three lemmas, three
propositions and the corollary. The development verifies both bounds of
Theorem~\ref{thm:main} with the explicit constants, together with the
interpolation inequality, the transfer to arbitrary sets of pairs, the
examples of Section~\ref{sec:examples} and the entropy formulation.
The verification is unconditional relative to Lean's standard classical
foundations: no result from the literature is assumed, the final theorems
carry no hypotheses beyond those stated here, and the development contains no
admitted proof and no project-defined axiom.
Theorem~\ref{thm:main} is
\texttt{Slopes.Projections.projection\_theorem}, which states it for the
cardinality and entropy definitions of $\SD(R;s)$ at once. Its
kernel-reported axioms are exactly \texttt{propext},
\texttt{Classical.choice} and \texttt{Quot.sound}. The estimates of other
authors quoted for comparison in Section~\ref{sec:intro} are not used in the
proofs and are not part of the formalisation. The source, build
instructions, audit procedure and a table matching each numbered result to
its Lean declarations are available in the accompanying
repository~\cite{LeanSlopes}.

\section{A large output from polynomial values}\label{sec:boxes}

We use Tao's construction by polynomial evaluation
\cite[Section~4, p.~16]{Tao}. A collision at the output gives the
forbidden quotient, and one chooses a scale at which the inputs grow
slowly. The new ingredient is a bound on how much the logarithm of
the size of the set can grow when we double the degree and the
number of bits in each coefficient.

Let $T_j$ consist of the values at $\rv$ of polynomials of total degree
at most $j$ with coefficients in $\{0,\ldots,2^j-1\}$. Different
polynomials can have the same value. We will only count the values.

For $1\le j<D$, consider $E=T_j\times T_j$. Each input projection
lies in $T_{j+1}$. Indeed, multiplication by $r_i$ increases the degree
by at most one, and adding two coefficients gives a number less than
$2^{j+1}$. On the other hand, $\pi_s$ is injective on $E$. A collision
between distinct points would require $y\ne y'$ and would give
\[
 s=\frac{x'-x}{y-y'} .
\]
The differences in this quotient have polynomial representatives
of degree at most $j$ and coefficient magnitudes less than $2^j$.
This contradicts minimality of $D$.

Write $\sigma=\SD(R;s)$ and $a_j=\log|T_j|$, using natural logarithms.
We have $a_j>0$ for $j\ge1$, since $0,1\in T_j$. The projection
inequality now gives $2a_j\le\sigma a_{j+1}$, whence
\begin{equation}\label{eq:log}
 1-\frac{\sigma}{2}\le1-\frac{a_j}{a_{j+1}}
 \le\log a_{j+1}-\log a_j .
\end{equation}
The left side is half the deficit we want to bound.
If we sum from $j=1$, the resulting estimate involves
$\log(a_D/a_1)$, which need not be bounded as $D$ grows.
What matters is to sum over a positive fraction of the $D$ scales.
The following lemma lets us start halfway up, where we can bound
the ratio of the two endpoint logarithms by a constant depending
only on $k$.

\begin{lemma}\label{lem:doubling}
For every $m\ge1$ one has $|T_{2m}|\le |T_m|^{2^{3k+1}}$.
\end{lemma}
\begin{proof}
For $k\ge1$ set $\ell=\lfloor m/k\rfloor+1$. Write each exponent
vector in a polynomial for $T_{2m}$ in the form
\[
 \alpha=\ell\omega+\tau,\qquad 0\le\tau_i<\ell .
\]
The two useful facts about this division are
\[
 \sum_i\tau_i\le k(\ell-1)\le m,\qquad
 \sum_i\omega_i\le 2m/\ell\le2k.
\]
Thus there are at most $\binom{3k}{k}\le 2^{3k}$ choices for
$\omega$. This number
depends only on $k$, even though the number of monomials can grow
with $m$. For each fixed $\omega$, factor out the monomial
$\mathbf z^{\ell\omega}$ and split every remaining coefficient into
two digits in base $2^m$. The contribution of this group at $\rv$
has the form
\[
 \rv^{\ell\omega}(u_\omega+2^m v_\omega),\qquad
 u_\omega,v_\omega\in T_m .
\]
Zero terms allow the same list of groups for every polynomial.
There are at most $|T_m|^2$ choices per group, proving the bound.
For $k=0$ only the splitting of the coefficient is needed.
\end{proof}

For $D\ge2$ take $m=\lfloor D/2\rfloor$ in the lemma. Sum
\eqref{eq:log} for $m\le j<2m$ to obtain
\[
 m(1-\sigma/2)\le\log(a_{2m}/a_m)\le(3k+1)\log 2 .
\]
Since $m\ge D/3$, this is the upper bound on the deficit in
Theorem~\ref{thm:main}. For $D=1$ it follows from $\sigma\ge0$.

\section{Sampling a polynomial multiplier}\label{sec:sample}

We now turn to the other inequality in Theorem~\ref{thm:main}.
The set $A$ will play the role of one side of the square in
Section~\ref{sec:intro}. In this section we work with a general
polynomial $f$ in one variable. Our aim is to estimate the size of
$A-f(\rho)A$ using information at several other arguments of $f$.

Let $A\subset\Q$ be finite and nonempty. Fix $K\ge1$ such that
$|A-A|\le K|A|$. We write $uA=\{ua:a\in A\}$.
For a nonnegative integer $c$ we say that $u$ has \emph{cost at most}
$c$ if
\[
 |A-uA|\le K^c|A|.
\]
For example, $1$ has cost at most one. We will also use the same
estimate for a general finite set $S$ in place of $uA$, saying that
$S$ has \emph{width at most} $c$ if $|A-S|\le K^c|A|$.
Thus the cost of a scalar measures the width of a particular set,
its dilate of $A$. The distinction matters because polynomial
evaluation also produces sums of such sets. All these bounds use
the same $A,K$ and make sense even at $K=1$.

\subsection{Elementary estimates}
We record the estimates needed to evaluate polynomials. The separate
bound for addition is useful because the two summands $uy,vy$ in
$(u+v)y$ use the same $y$.

\begin{lemma}\label{lem:rules}
Suppose that $S,T$ have widths at most $c,d$, respectively, and that
$u,v$ have costs at most $e,f$. Then
\begin{enumerate}
\item $|S-T|\le K^{c+d}|A|$. The sets $uS$ and $A+S$ have widths at
most $e+c$ and $3+c$, respectively.
\item The cost of $uv$ is at most $e+f$, as is that of $u/v$ if
$v\ne0$. The cost of $u+v$ is at most $e+f+3$.
\item If $a\in\Z$ and $|a|\le2^h$ for an integer $h\ge0$, the cost
of $a$ is at most $7(h+1)+2$.
\end{enumerate}
\end{lemma}
\begin{proof}
We use Ruzsa's triangle inequality
\[
 |U-W|\,|V|\le |U-V|\,|V-W| .
\]
Indeed, fix one representation $u-w$ of each difference and record
$(u-v,v-w)$ for each $v\in V$. Adding recovers the difference, hence
its chosen representation and then $v$. We also use the
Pl\"unnecke--Ruzsa estimates
\[
 |A+A|\le K^2|A|,\qquad |A-A-A|\le K^3|A|
\]
in the form following from the minimum-growth argument of Petridis
\cite{Petridis}.

For $S-T$ use $A$ as the intermediate set. For $A-uS$ use $uA$,
observing that $|uA-uS|=|A-S|$ when $u\ne0$. The case $u=0$ is
immediate. For $A-(A+S)=(A-A)-S$ use $A$ as the intermediate set.
This proves part~1. Applying it to $S=vA$ gives the product estimate.
For inversion use $|A-v^{-1}A|=|A-vA|$.

For each element of $A-(u+v)A$ fix a representation $x-(u+v)y$.
Given any $a,b\in A$, record
\[
 (x-a-b,\ a-uy,\ b-vy).
\]
The sum specifies the chosen representation, after which the last
two coordinates give $a,b$. The number of triples is bounded by
$K^{3+e+f}|A|^3$. Dividing by $|A|^2$ proves the sum estimate.

Finally $A-2A\subseteq A-A-A$, and $A-(-1)A=A+A$. Thus multiplication
by two costs at most three, and multiplication by $-1$ at most two.
Starting with zero and reading one binary digit at a time adds at most
$3+1+3=7$ units of cost per digit. Allow $h+1$ digits and the sign.
\end{proof}

The logarithmic cost of an integer multiplier is classical. Bukh
\cite[Theorem~3]{Bukh} gives a bound for sums of several integer
dilates.

\subsection{Recovering several differences at once}

Let $f\in\Q[z]$, and suppose we know how to control $A-f(t)A$ at
several points $t$. Direct interpolation expresses $f(\rho)$ as a
linear combination of the $f(t)$, but applying Lemma~\ref{lem:rules}
to this expression adds their costs. We will interpolate
a single polynomial that encodes $n$ separate elements of $A-f(\rho)A$.
This allows us to divide the sum of the costs by $n$.
There is a second issue. Multiplying by $f$ can increase the degree,
so we need more than $n$ samples. Each extra sample could introduce
an unwanted factor of $|A|$. We will use the high coefficients of a
second polynomial to cancel those factors.

\begin{lemma}[Sampling inequality]\label{lem:sample}
Let $n,b\ge1$ be integers, let $\deg f<b$, and let
$t_1,\ldots,t_{n+b}$ be distinct rational numbers different from
$\rho\in\Q$. Suppose that for every $i$ the costs of $t_i-\rho$ and
$f(t_i)$ are at most $c$ and $w$, respectively. Then
\begin{equation}\label{eq:sample}
 \frac{|A-f(\rho)A|}{|A|}
 \le K^{(1+b/n)\left(w+(2n+b)(c+3)\right)} .
\end{equation}
\end{lemma}

\begin{proof}
Put $U=A-f(\rho)A$. For each $v\in U$ choose, once and for all,
$x(v),y(v)\in A$ with $y(v)-f(\rho)x(v)=v$.
Choose independently
\[
 v_0,\ldots,v_{n-1}\in U,\qquad a_0,\ldots,a_{b-1}\in A .
\]
Writing $z=\rho+\xi$, form the polynomials
\[
 \begin{aligned}
 X(\rho+\xi)&=\sum_{j<n}x(v_j)\xi^j,\\
 Y(\rho+\xi)&=\sum_{j<n}y(v_j)\xi^j+\sum_{j<b}a_j\xi^{n+j},\\
 F(z)&=Y(z)-f(z)X(z).
 \end{aligned}
\]

\emph{Recovery.} The $n+b$ values $F(t_i)$ determine $F$, since
$\deg F<n+b$. To see how to read the original choices from $F$,
write $f(\rho+\xi)=\sum_{i\ge0} f_i\xi^i$.
For $0\le j<n$ the coefficient of $\xi^j$ in $F(\rho+\xi)$ equals
\begin{equation}\label{eq:triangular}
 v_j-\sum_{i=1}^j f_i\,x(v_{j-i}).
\end{equation}
The constant coefficient is $v_0$. If $n\ge2$, the linear
coefficient is $v_1-f_1x(v_0)$, so it gives $v_1$ because $x(v_0)$
has already been fixed. Continuing in increasing order determines
every $v_j$. Now $X$ is known, so $Y=F+fX$ gives the remaining $b$
choices $a_j$.

\emph{Counting the samples.} At any one sample point the whole
polynomial $f$ enters through the single number $f(t)$. This is why
the cost $w$ in \eqref{eq:sample} appears only once inside the
parentheses. Fix $t=t_i$. The set of possible values
of $X(t)$ is contained in the set obtained by starting at $\{0\}$ and
repeating the operation
\[
 S\longmapsto A+(t-\rho)S
\]
$n$ times. Each operation adds at most $c+3$ to the width by
Lemma~\ref{lem:rules}. For $Y(t)$ we use $n+b$ operations. Multiplying
the first set by $f(t)$ costs at most $w$ more. The difference estimate
in the same lemma therefore bounds the number of possible values
of $F(t)$ by
\[
 K^{w+(2n+b)(c+3)}|A| .
\]
The recovery argument gives an injection into the product of these
$n+b$ sets. It follows that
\[
 |U|^n|A|^b\le
  \left(K^{w+(2n+b)(c+3)}|A|\right)^{n+b}.
\]
Cancel the powers of $|A|$ and take an $n$th root.
\end{proof}

The high coefficients of $Y$ serve a specific purpose. They supply
the factor $|A|^b$ on the left, exactly canceling the extra $b$
copies of $|A|$ introduced by sampling. Without them the estimate
would retain a factor $|A|^{b/n}$ in a bound intended to depend
only on $K$ and the sampling parameters.

\section{Two interpolation steps per variable}\label{sec:cost}

In this section assume also that $|A-r_iA|\le K|A|$ for
$1\le i\le k$. The cost of multiplying a scalar by one of the
$r_i$ is then at most one extra unit. The method of
\cite[Proposition~2.1(ii)--(v)]{Tao} estimates monomials separately.
There can be on the order of $D^k$ of them, each costing order $D$
for fixed $k$. We seek a bound linear in $D$ for the entire
polynomial.

\subsection{Why split the exponents?}

Consider first a single variable. Sampling a degree-$D$ polynomial
at integers of size comparable to $D$ can introduce a term of size
$D^D$, which takes order $D\log D$ bits to write. Lemma~\ref{lem:rules}
would then charge us for the logarithm. We can avoid it by replacing
one long interpolation with two shorter ones.

Take $b=\lfloor\sqrt D\rfloor+1$. Grouping exponents by quotient and
remainder upon division by $b$ writes $P(r)=G(r^b,r)$ with both
degrees of $G$ less than $b$. For instance, with $D=7$ and $b=3$,
\[
 G(u,v)=(a_0+a_1v+a_2v^2)+u(a_3+a_4v+a_5v^2)+u^2(a_6+a_7v).
\]
Choose two lists of small integer samples. The bounds flow from
$G(t,t')$ to $G(t,r)$ for each fixed $t$, and then from $G(t,r)$
to $G(r^b,r)$. Each list has length $O_k(b)$. Now the substituted
powers require only $O_k(b\log(2b))$ bits, and even the coarser
bound $O_k(b^2)$ will suffice. Repeated multiplication gives a cost of $O(b)$
for $r^b$. Subtracting either center, $r$ or $r^b$, from a sample
therefore costs $c=O_k(b)$. With $n$ proportional to $b$, the term
$(2n+b)(c+3)$ in \eqref{eq:sample} is therefore $O_k(b^2)=O_k(D)$.

\subsection{A uniform bound on the cost}

For clarity we give all the parameters of the estimate. Set
\[
 b=\lfloor\sqrt D\rfloor+1,\quad z=4k+1,\quad
 p=\lfloor\log_2(z+1)\rfloor+1,\quad F=b(p+b+1).
\]
Here $F$ bounds the increase in the base-two logarithm of the
coefficient bound in one substitution. We take $n=zb$ in the sampling inequality. This keeps the multiplier
of $w$ close to one through $2k$ applications.

\begin{proposition}\label{prop:poly}
If $P$ has total degree at most $D$ and integer coefficients of
magnitude at most $2^D$, the cost of $P(\rv)$ is at most
\begin{equation}\label{eq:B}
 B=(8k+1)\big(16(D+1)+400kF\big).
\end{equation}
Consequently the cost of the quotient in \eqref{eq:ratio} is at most $2B$.
\end{proposition}

\begin{proof}
\emph{Splitting one variable.}
Write the polynomial in its first variable as $\sum_{j=0}^D a_j r^j$,
where the $a_j$ are polynomials in the remaining variables. Set
$a_j=0$ beyond degree $D$. Since $D<b^2$, division of each exponent
by $b$ gives
\begin{equation}\label{eq:block}
 \sum_{j=0}^D a_jr^j=G(r^b,r),\qquad
 G(u,v)=\sum_{j<b}u^j\sum_{i<b}v^i a_{jb+i}.
\end{equation}
The two new degrees are less than $b$. To bound $G(r^b,r)$ we
need bounds on $G(t,r)$ for the first list of samples. Each of
these in turn needs bounds on $G(t,t')$ for the second list.
This is the order in which we choose the samples. The estimates
then run in reverse, as in the example above. After choosing both
samples we have one fewer original variable. Repeating the procedure
gives $2k$ substitutions along each sequence of choices.

\emph{One substitution.}
At a center $\rho$ use the integers $1,\ldots,(z+1)b$,
negating all of them if $\rho>0$. They avoid $\rho$, and their
magnitudes are at most $2^{p+b}$ because $z+1\le2^p$ and $b\le2^b$.
By Lemma~\ref{lem:rules} the sample points cost at most $7(p+b+1)+2$.
The center, either $r$ or $r^b$, costs at most $b+1$. Allowing
also for negation and addition, we may take
\[
 c=15(p+b)+15
\]
for the cost of each difference from the center.

For the coefficient bound, leave each variable yet to be sampled
as an indeterminate. For example, in the first interpolation we
evaluate $v$ at $r$ when applying Lemma~\ref{lem:sample}, but keep
$v$ formal when bounding the coefficients of $G(t,v)$ at a sample
$t$. Thus the denominator of $r$ never enters this estimate.

If each coefficient before a substitution has magnitude at most
$2^h$, the new bound is $2^{h+F}$. Indeed, for each monomial in
the variables left over, the new coefficient is a sum of at most
$b$ old coefficients times powers of the chosen integer. The factor
by which its bound grows is at most
$(1+2^{p+b})^b\le2^F$. No degree in the remaining original variables
increases.

\emph{Accumulating the costs.}
At each application of \eqref{eq:sample} the coefficient of the
sampled cost $w$ is $1+1/z$. We chose $z$ large enough that, through
all $2k$ applications, this factor can be absorbed by a linear
function of the number of steps. More precisely, use the bound
\[
 T(i,h)=(z+2i)\big(16(h+1)+200iF\big)
\]
when there are $i$ substitutions left and the current coefficient
bound is $2^h$. At $i=0$ we have an integer, and
Lemma~\ref{lem:rules} suffices. With $i+1$ substitutions left, every
sample leaves $i$ substitutions with coefficient bound $2^{h+F}$.
By induction the same $w=T(i,h+F)$ works at every sample. We can
therefore apply \eqref{eq:sample} once with this value of $w$.
The required inequality is
\begin{equation}\label{eq:budget}
 \left(1+\frac1z\right)
 \left(T(i,h+F)+(2z+1)b(c+3)\right)\le T(i+1,h).
\end{equation}
To verify it, use $2i\le z$ to obtain
$(1+1/z)(z+2i)\le z+2i+2$. After this replacement the increase in
the second factor of $T$ still available is $(200-16)F=184F$.
This covers the error since
\[
 (2z+1)b(c+3)\le54zF,\qquad
 54(z+1)F\le184(z+2i+2)F.
\]
The condition $2i\le z$ holds at every step because $i<2k$.
Taking $i=2k$ and $h=D$ gives \eqref{eq:B}. The quotient follows
from Lemma~\ref{lem:rules}.
\end{proof}

\begin{corollary}\label{cor:vector}
The bounds $B$ and $2B$ of Proposition~\ref{prop:poly} hold for a
finite nonempty set $A$ in any rational vector space under the same
hypotheses $|A-A|\le K|A|$ and $|A-r_iA|\le K|A|$.
\end{corollary}
\begin{proof}
For the scalar $u$ to be bounded, choose a rational linear functional
injective on $A\cup(A-uA)$. To construct it, treat the finitely many
nonzero pairwise differences in this union one at a time. If the
current functional vanishes at the next difference, add a rational
multiple of a functional nonzero there. Only finitely many multiples
are forbidden by the differences treated so far and the one now
being treated. A functional nonzero at a specified nonzero vector
exists by extending that vector to a basis.

Passing to the image preserves $|A|$ and $|A-uA|$, and cannot
increase the input difference-set sizes. Apply the proposition in
$\Q$.
\end{proof}

\section{From small dilates to a projection bound}\label{sec:transfer}

We have a bound for $|A-sA|$ provided all the input differences
$A-rA$ are small. In \eqref{eq:proj} we start with projections of an
arbitrary set of pairs, which need not contain a large Cartesian
product. The next argument finds a single set $A$ that works for
all input slopes. This plays the role of Tao's reduction from
dependent variables to independent ones \cite[Theorem~3.2]{Tao}.
Here the hypothesis concerns dilates of a single finite set.

Keep one pair for each output and view the retained pairs as
edges of a bipartite graph. If there are many edges, we can find
a rectangle $U\times A$ containing many of them such that
\emph{every} $x\in U$ and $a\in A$ are joined by many three-edge
walks in the retained graph. The walks may leave the rectangle.
For each input slope the alternating sum of the three edge labels
on a walk gives the label of $(x,a)$. This lets us pass from
projections of the edge set to projections of the entire rectangle.

This is an instance of the graph form of the
Balog--Szemer\'edi--Gowers theorem \cite{TV}. We adapt the three-edge walk argument of Sudakov,
Szemer\'edi and Vu \cite[Lemma~4.2 and proof of Theorem~4.1]{SSV}.
We keep track of the number of edges left in the selected rectangle
and use the same walks for every direction.

\begin{proposition}\label{prop:transfer}
Let $C$ be a nonnegative integer. Suppose that for every finite
nonempty $A\subset\Q$ and every $K\ge1$,
\[
 |A-rA|\le K|A|\quad(r=1,r_1,\ldots,r_k)
 \qquad\Longrightarrow\qquad |A-sA|\le K^C|A|.
\]
Then $\SD(R;s)\le 2-1/(14C+8)$.
\end{proposition}

\begin{proof}
Fix $E$ and set $N=\max_{r\in R}|\pi_r(E)|$. Keep one pair from
$E$ for each value of $\pi_s$, and call the retained set $E'$.
Think of $E'$ as the edge set of a bipartite graph whose parts are
the two coordinate projections of $E$. Each has size at most $N$.
Write
\[
 |\pi_s(E)|=|E'|=2\eta N^2,\qquad 0<\eta\le1/2.
\]
Thus $2\eta$ measures the number of distinct outputs as a fraction
of the trivial bound. It suffices to force $\eta$ to decrease as a
power of $N$.

\emph{Finding many three-edge walks.}
We seek sets $U,A$ in the left and right parts such that at least
$\eta^2N^2$ edges run between them and every $x\in U$, $a\in A$ are
joined by at least $\eta^6N^2$ walks of length three in $E'$.

A walk $x,v,u,a$ can be built by choosing a neighbor $u$ of $a$
and then a common neighbor $v$ of $x,u$. We want the second choice
to have many possibilities for most of the first choices.
Call an ordered pair of left vertices bad if it has fewer than
$\eta^4N$ common neighbors. For a right vertex $y$ let $S_y$ be its
neighborhood. Let $L_y$ be the number of edges incident with $S_y$
and $B_y$ the number of bad ordered pairs in $S_y$. We have
\[
 \sum_y L_y\ge4\eta^2N^3,\qquad \sum_y B_y\le\eta^4N^3.
\]
In the first sum a left vertex of degree $d$ belongs to $d$ of the
sets $S_y$ and contributes $d$ edges to each. Cauchy--Schwarz gives
the stated bound on the sum of squares. Each bad pair is counted fewer than
$\eta^4N$ times in the second sum. Hence some $y$ has
$\eta^2 L_y-B_y\ge3\eta^4N^2$.

Delete from $S_y$ each vertex with more than $\eta^2N$ bad partners
in $S_y$. We lose at most $B_y/(\eta^2 N)$ vertices, each incident
with at most $N$ edges. The remaining set $U$ is incident with at
least $3\eta^2N^2$ edges. Take $A$ to be the right vertices with at
least $2\eta^2N$ neighbors in $U$. There are at least $\eta^2N^2$
edges between $U$ and $A$. For fixed $x\in U$ and $a\in A$, at
least $\eta^2N$ neighbors $u$ of $a$ in $U$ are good partners of
$x$. Each gives at least $\eta^4N$ choices of $v$ for a walk
$x,v,u,a$. This proves the claim.

\emph{From walks to full sumsets.}
For every finite nonzero input $r$, record the three edge labels
\[
 (x+rv,\ u+rv,\ u+ra)\in\pi_r(E')^3 .
\]
Their alternating sum is $x+ra$. Fixing one representation $(x,a)$
for each member of $U+rA$, we recover $x,a$ from that sum and then
$v,u$ from the first and last entries. Thus
\[
 |U+rA|\,\eta^6 N^2\le N^3 .
\]
This is a bound on the full sumset, even for pairs $(x,a)$ that
were never edges. The same $U,A$ work for every $r$.

Apply the triangle inequality with intermediate set $-U$ to get
\[
 |A-rA|\,|U|\le |U+A|\,|U+rA|\le\eta^{-12}N^2 .
\]
Since $|U||A|\ge\eta^2N^2$, the hypothesis applies with
$K=\eta^{-14}$. Use it for the output and apply the triangle
inequality once more, now with intermediate set $-A$. We obtain
\[
 \eta^2N^2\le |U+sA|
 \le \frac{|U+A|\,|A-sA|}{|A|}
 \le\eta^{-6-14C} N .
\]
Here the first inequality uses the injectivity of $\pi_s$ on the
retained edges between $U$ and $A$. Thus $N\le\eta^{-(14C+8)}$,
or equivalently
\[
 |\pi_s(E)|\le2N^{2-1/(14C+8)} .
\]

\emph{Removing the factor two.}
For two finite sets of pairs $E,F$, use the set of all
$(x+tu,y+tv)$ with $(x,y)\in E$, $(u,v)\in F$. Choose $t\in\Q$
so that $(a,b)\mapsto a+tb$ is injective on
$\pi_s(E)\times\pi_s(F)$. Only finitely many values are forbidden.
The output sizes multiply, and each input size is at most the
corresponding product. Iterating with $m$ copies of $E$ gives
$|\pi_s(E)|^m\le2(N^m)^{2-1/(14C+8)}$. Take $m$th roots and let
$m$ tend to infinity.
\end{proof}

\begin{proof}[Completion of the proof of Theorem~\ref{thm:main}]
Propositions~\ref{prop:poly} and \ref{prop:transfer} give
$2-\SD(R;s)\ge1/(28B+8)$. To simplify $B$, note that $b^2\le4D$ and
$F=b(p+b+1)\le4(p+2)D$. Thus
\[
 \begin{aligned}
 16(D+1)+400kF&\le 1600(k+1)(p+2)D,\\
 B&\le12800(k+1)^2(p+2)D.
 \end{aligned}
\]
It follows that $28B+8\le360000(k+1)^2(p+2)D$, which is the
required lower bound on the deficit. Section~\ref{sec:boxes} supplied
the other inequality.
\end{proof}

\section{Dependence on the number of slopes}\label{sec:examples}

Theorem~\ref{thm:main} holds for any fixed number of inputs.
We now let that number grow. Among pairs $(R,s)$ as in
Section~\ref{sec:intro} with $k$ extra inputs and complexity
\emph{exactly} $D$, how small can the deficit be? Write
$\delta(k,D)$ for its infimum. For $k\ge1$ let $\delta_*(k,D)$ denote
the infimum with the additional requirement
\begin{equation}\label{eq:power}
 s=1+\sum_{i=1}^k r_i^D.
\end{equation}
In the examples below we use a separate block of monomials for
each extra input. The output will separate both coordinates on
every block. As the long sides of the blocks grow, each extra
input will cause substantial growth on just its own block.

\begin{theorem}\label{thm:examples}
For $k,D\ge1$,
\[
 \delta(k,D)\le\delta_*(k,D)\le\frac{2}{kD+1},
 \qquad \delta_*(k,D)\ge\frac1{92kD}.
\]
At complexity one and in the case of no additional slopes we have
\[
 \frac1{560(k+1)}\le\delta(k,1)\le\frac2{k+1}\quad(k\ge0),
 \qquad \delta(0,D)\le\frac2{D+1}\quad(D\ge1).
\]
\end{theorem}

Thus the infimum $\delta_*(k,D)$ for the power sums in
\eqref{eq:power} has order $1/(kD)$. The upper bound asserts that
suitable choices of the slopes approach this scale. Without the power-sum restriction, Theorems~\ref{thm:main}
and \ref{thm:examples} give, for $k,D\ge1$,
\[
 \frac{c_k}{D}\le\delta(k,D)\le\frac{2}{kD+1}.
\]
In particular, no single positive constant can replace $c_k$ for
all $k$. Even for fixed $D$, the upper bound tends to zero as $k$
grows. The two bounds leave a gap in their dependence on $k$.
At $D=1$ the separate affine estimate closes this gap up to an
absolute factor.

\subsection{An example with one thin direction per block}

\begin{figure}[htb]
\centering
\begin{tikzpicture}[x=.52cm,y=.52cm,thick]
\begin{scope}
\draw[->] (-.5,-.6)--(6.2,-.6) node[right] {$\alpha_1$};
\draw[->] (-.5,-.6)--(-.5,4.9) node[above] {$\alpha_2$};
\foreach \x in {0,1,2} \foreach \y in {0,1,2,3,4}{
  \fill (\x,\y) circle (2.0pt);
}
\foreach \x in {3,4,5} \foreach \y in {0,1,2,3,4}{
  \draw (\x,\y) circle (2.0pt);
}
\draw[densely dashed] (2.5,-.3)--(2.5,4.4);
\node at (2.5,-1.6) {$X+fY$};
\end{scope}
\begin{scope}[shift={(10.2,0)}]
\draw[->] (-.5,-.6)--(6.2,-.6) node[right] {$\alpha_1$};
\draw[->] (-.5,-.6)--(-.5,4.9) node[above] {$\alpha_2$};
\foreach \x in {0,1,2} \foreach \y in {0,1,2,3,4}{
  \fill (\x,\y) circle (2.0pt);
}
\foreach \y in {0,1,2,3,4}{\draw (3,\y) circle (2.0pt);}
\draw[densely dashed] (2.5,-.3)--(2.5,4.4);
\node at (2.5,-1.6) {$X+z_1Y$};
\end{scope}
\end{tikzpicture}
\caption{The first block for $k=2$, $D=3$, $L=5$. Filled dots mark
the original box. Open dots mark new positions with $\alpha_1\ge3$. The output exposes a whole copy of $Y$, whereas
the first input adds only one column. The term $z_2^3Y$, omitted
from the drawing, stays to the left of the cut.}
\label{fig:boxes}
\end{figure}
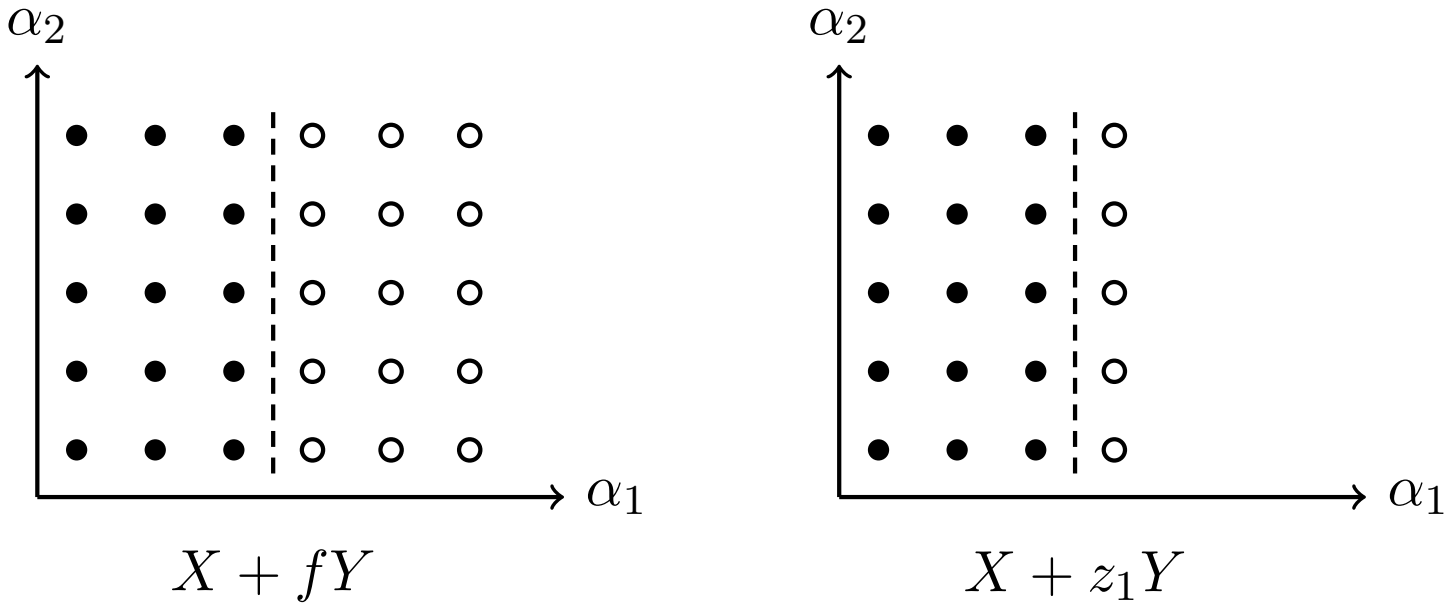

For $k=2$, picture two rectangles of monomials, of dimensions
$D$ by $L$ and $L$ by $D$, with $L$ large. Multiplication by $z_1$
moves either rectangle one step horizontally. The new column is a
fraction $1/D$ of the first rectangle and only $1/L$ of the second.
The output contains both $z_1^D$ and $z_2^D$, so on each rectangle
one of its shifts moves the entire rectangle past its short side.
Figure~\ref{fig:boxes} illustrates the first rectangle.

Fix $k,D\ge1$ and a positive integer $L$, and let $H=2^L$. Work
first with polynomials in $z_1,\ldots,z_k$ and the formal multiplier
$f=1+\sum_i z_i^D$. For $1\le j\le k$, let $A_j$ consist of all
polynomials with coefficients in $\{0,\ldots,H-1\}$ supported on
\[
 0\le\alpha_j<D,\qquad 0\le\alpha_i<L\quad(i\ne j).
\]
The box has $m=DL^{k-1}$ positions, so $|A_j|=H^m$. For $X,Y\in A_j$
consider $X+fY$. Its terms with $j$th exponent at least $D$ are
exactly $z_j^D Y$. Reading them determines $Y$, and hence also $X$.

In $X+z_iY$ the union of the two supports adds at most
one layer to the box in direction $i$. Thus the number of available
positions is at most
\[
 \begin{cases}
 m(1+1/D),&i=j,\\
 m(1+1/L),&i\ne j.
 \end{cases}
\]
Each position has fewer than $2H$ possible coefficients. For the
directions $0,1,\infty$, $m$ positions suffice. Figure~\ref{fig:boxes}
shows how the output and an input use the thin direction.

\emph{Specializing the variables.}
Choose distinct rationals $r_i>1$ such that all distinctions between
the finitely many polynomials used in these counts are preserved.
We can at the same time require $s=f(\rv)$ to have complexity
exactly $D$. Indeed there are only finitely many candidate pairs
$P,Q$ at smaller positive complexity. When $Q$ is a nonzero
polynomial, $fQ-P$ is nonzero because
$\deg(fQ)=D+\deg Q>\deg P$ for $P\ne0$, and the case $P=0$ is
immediate. Avoid all their zero sets, as well as those of the
differences of the polynomials being distinguished. To do this,
take the product of the finitely many nonzero polynomials. Choose
the first $k-1$ rationals inductively so that one nonzero coefficient
in the last variable remains nonzero, then avoid the finitely many
roots in that variable. Distinctness can be imposed by including the
factors $z_i-z_j$ for $i<j$. The formula for $f$ supplies the upper
bound on complexity and gives $s>r_i$ for every $i$.

\emph{Combining the blocks.}
Use the product construction at the end of
Proposition~\ref{prop:transfer} to combine all $k$ evaluated squares
$A_j\times A_j$ into one set in $\Q^2$. The output has size $H^{2km}$.
For any given $i$, just one block contributes the factor $1+1/D$
in the count of positions. Thus the maximum input size is at most
\[
 (2H)^{m(k+1/D+(k-1)/L)}\le(2H)^{m(k+1/D+k/L)}.
\]
Substituting $H=2^L$ into \eqref{eq:proj} and canceling $m\log 2$
gives
\[
 2kDL^2\le\SD(R;s)\big((kD+1)L+kD\big)(L+1).
\]
Letting $L$ grow yields $\delta_*(k,D)\le 2/(kD+1)$. The slopes may
change with $L$. Equivalently, for every $\varepsilon>0$ there is
a configuration satisfying \eqref{eq:power} of exact complexity
$D$ with deficit less than
$2/(kD+1)+\varepsilon$.

\subsection{The complementary estimates}

\begin{proof}[Completion of the proof of Theorem~\ref{thm:examples}]
The unrestricted infimum is at most the restricted one.
For \eqref{eq:power}, each $r_i^D$ costs at most $D+1$ by repeated
multiplication starting at one. Addition costs at most three beyond
the sum of the two costs. Hence $s$ costs at most $1+k(D+4)$.
Apply Proposition~\ref{prop:transfer} and use
$14(1+k(D+4))+8\le92kD$.

For complexity one, each of $P,Q$ is affine linear with coefficients
of magnitude at most two. An integer of that size costs at most
$16$ by Lemma~\ref{lem:rules}. Each term $a_i r_i$ therefore costs
at most $17$, and adding it costs another three. Starting with the
constant term gives a bound $16+20k$ for each polynomial.
The quotient and transfer estimates yield
\[
 2-\SD(R;s)\ge \frac1{28(16+20k)+8}\ge\frac1{560(k+1)} .
\]
For $k\ge1$ the upper bound at $D=1$ follows from the construction.
Finally, at $k=0$ take $s=2^D$ as in Section~\ref{sec:intro}. It
has exact complexity $D$ since a nonzero integer denominator has
magnitude at least one. The calculation there gives
$\delta(0,D)\le 2/(D+1)$, including the remaining case $D=1$.
\end{proof}

\section{Equivalence with the entropy formulation}\label{sec:entropy}

The projection problem can also be stated for a pair of dependent
random variables. We give the fixed-slope form of Ruzsa's correspondence
between sumset estimates and entropy inequalities \cite{Ruzsa},
following Green and Ruzsa \cite[Section~2]{GR}.
Write $H(W)=-\sum_w p(w)\log p(w)$ for the Shannon entropy of a
finite random variable of law $p$, with $0\log0=0$.

\begin{proposition}\label{prop:entropy}
For each $\sigma\ge0$, \eqref{eq:proj} is equivalent to
\begin{equation}\label{eq:entropy}
 H(\pi_s Z)\le \sigma\max_{r\in R} H(\pi_r Z)
\end{equation}
for every finitely supported random pair $Z$ in $\Q^2$ with arbitrary
real probabilities. In particular, both inequalities hold at the same
least exponent.
\end{proposition}

\begin{proof}
Assume \eqref{eq:entropy}. Given $E$, choose one representative per
output and make $Z$ uniform on these representatives. The output
entropy is $\log|\pi_s(E)|$. Each input entropy is bounded by the
logarithm of its support size, and hence by $\log|\pi_r(E)|$. This
proves \eqref{eq:proj}.

For the converse the difficulty is that support sizes may poorly
reflect probabilities. We will take many independent copies. On
a set of probability at least one half, all the projected masses
will then lie in narrow ranges on the logarithmic scale. This
allows us to apply the cardinality inequality to a single set
simultaneously for all the directions.

Assume \eqref{eq:proj} and fix $Z$. For $r\in R\cup\{s\}$
write $p_r$ for the law of $\pi_r Z$. The random variable
\[
 I_r=-\log p_r(\pi_r Z)
\]
has mean $H_r=H(\pi_r Z)$ and finite variance $V_r$.
Put $H_*=\max_{r\in R} H_r$.

We can encode $m$ independent copies of $Z$ in a single rational
pair $Z^{(m)}$ while preserving the information in each projection.
Indeed, to combine two independent pairs $Z_1,Z_2$, form $Z_1+tZ_2$.
Choose $t\in\Q$ so that $(a,b)\mapsto a+tb$ is injective on the
product of the two projected supports for \emph{every} listed
direction. There are only finitely many exclusions. In each direction
the projected mass of the encoded value is the product of the two
masses, so its negative logarithm is the sum of the two information
variables. After iteration the information $I_r^{(m)}$ of the encoded
projection has mean $mH_r$ and variance $mV_r$.

Fix $\varepsilon>0$. The expected sum of
$(I_r^{(m)}-mH_r)^2$ over all directions in $R\cup\{s\}$ is
$m\sum_r V_r$. Thus for sufficiently large $m$ the simultaneous event
\[
 |I_r^{(m)}-mH_r|\le m\varepsilon\quad(r\in R\cup\{s\})
\]
has probability at least $1/2$. Let $E_m$ be the set of values of
$Z^{(m)}$ on this event.

For each input, every value present in its projection of $E_m$ has
unconditional probability at least $\exp(-m(H_*+\varepsilon))$.
For the output, every value present has unconditional probability
at most $\exp(-m(H_s-\varepsilon))$, and these values together have
mass at least $1/2$. Consequently
\[
 |\pi_s(E_m)|\ge\tfrac12\exp(m(H_s-\varepsilon)),\qquad
 \max_{r\in R}|\pi_r(E_m)|\le\exp(m(H_*+\varepsilon)).
\]
Apply \eqref{eq:proj}, take logarithms and divide by $m$. Letting
$m$ tend to infinity and then $\varepsilon$ decrease to zero proves
\eqref{eq:entropy}.
\end{proof}

\section*{Acknowledgements}

The author orchestrated large language models, including ChatGPT from
OpenAI and Claude from Anthropic, to resolve the problem and to formalise
the proofs in Lean~\cite{LeanSlopes}. The author takes responsibility for the mathematical
correctness of the paper.

\end{document}